\documentclass[letterpaper,journal]{IEEEtran}
\usepackage{iftex}
\ifPDFTeX
  \usepackage{amsmath,amsfonts,amssymb}
\else
  \usepackage{amsmath}
  \usepackage{newtxtext,newtxmath}
\fi
\usepackage{array}
\usepackage{url}
\usepackage{graphicx}
\usepackage{cite}
\usepackage{mathrsfs}
\usepackage{booktabs}

\newtheorem{theorem}{Theorem}
\newtheorem{lemma}{Lemma}

\newtheorem{proposition}{Proposition}

\begin{document}

\title{Certified Semi-Infinite Peak-Constrained Least-Squares Design\\via Mahalanobis Band Screening}

\author{Haijie~Yang, Yixuan~Dong, Fuji~Yang, Bingo~Wing-Kuen~Ling
\thanks{H. Yang and Y. Dong contributed equally to this work and are co-first authors.}
\thanks{H. Yang, Y. Dong, F. Yang and W.-K. Ling are with the Center for Integrated Circuits and Artificial Intelligence, Tsientang Institute for Advanced Study, Hangzhou, China. Corresponding author: Bingo Wing-Kuen Ling (e-mail: wkling@tias.ac.cn).}
\thanks{This work was supported by Tsientang Institute for Advanced Study, Hangzhou, China.}
}

\maketitle

\begin{abstract}
Peak-constrained least-squares (PCLS) design---of FIR filters, antenna-array beampatterns, and mask-constrained systems---is a \emph{semi-infinite} program: the peak specification must hold at every point of a continuum of frequencies or angles. Universal practice discretizes the continuum into a dense grid and solves a finite quadratic program (QP). We show this is unsound: a standard FIR PCLS design whose $15N$-point grid solution satisfies every grid constraint can violate the stopband specification between grid points; increasing the density to $200N$ still does not restore feasibility, and no grid is self-certifying. The only existing exact alternative, an interval sum-of-squares (KYP) semidefinite program, restores the guarantee but carries $\mathcal{O}(M^2)$ semidefinite variables and does not scale. We resolve this tension with \emph{Mahalanobis band screening}: a coarse-grid QP plus a feasibility-restoring exchange yields a continuum-feasible point whose Mahalanobis safe ellipsoid provably contains the semi-infinite optimum; an exact per-band certificate---computed by Chebyshev colleague rootfinding on a trigonometric polynomial---then proves that entire frequency bands are inactive at the optimum, collapsing the design to a tiny reduced QP. We prove the Mahalanobis ellipsoid is the tightest quadratic safe region, and show the certificate is possible only in this geometry: for cosine-structured PCLS the spherical (GAP-Safe) radius is provably $\sqrt{(n_{\mathrm{obj}}/2+\mu)/\mu}\approx 10^3$--$10^4$ times too large. Experiments on FIR and multiband designs and a ULA beamformer give certified-optimal designs at grid-QP cost---up to $48\times$ faster than the exact KYP-SDP and faster than the uncertified dense grid at large order.
\end{abstract}

\begin{IEEEkeywords}
Beamforming, Chebyshev polynomials, convex optimization, FIR filter design, Mahalanobis distance, peak-constrained least squares, safe screening, semi-infinite programming.
\end{IEEEkeywords}

\section{Introduction}
\label{sec:intro}

Peak-constrained least-squares (PCLS) optimization, introduced by Adams \cite{1,3} and developed extensively by Ling \textit{et al.} \cite{4,5,6}, is a workhorse for designing FIR digital filters and antenna-array beampatterns subject to spectral-mask specifications, with ongoing activity in convex-optimization-based filter design \cite{20,21}. The design minimizes a least-squares (LS) error subject to \emph{peak} constraints on the frequency or angular response. Because the response varies continuously, the peak constraints hold over a \emph{continuum}: a spectral mask $L(\omega)\le |H(\omega)|\le U(\omega)$ for all $\omega$ in a band is a semi-infinite constraint \cite{18}.

The universal engineering practice is to discretize the continuum into a finite grid of $m$ frequency points and solve the resulting convex QP \cite{7,8,22}. This has two well-known defects. First, the gridded solution is guaranteed to meet the specification only \emph{at the grid points}; between them the response can violate. The standard remedy is empirical---take a dense grid, e.g., $m\approx 15N$ points for an order-$N$ filter \cite{7}---but this provides no certificate. We make the defect concrete: Fig.~\ref{fig:motivating} shows a tight-spec FIR lowpass design whose $15N$-grid solution satisfies every grid constraint yet violates the stopband bound by $2.7\%$ between grid points, and Table~\ref{tab:density} shows that \emph{no} finite grid density up to $200N$ restores feasibility for this instance. Second, the QP cost grows superlinearly with $m$, so caution (finer grids) is paid for in compute.

The exact alternative replaces the continuum mask by a sum-of-squares (SOS) representation of a nonnegative trigonometric polynomial, via the Kalman--Yakubovich--Popov (KYP) / bounded-real lemma \cite{9,10}. Davidson, Luo and Sturm \cite{10} showed this yields an exact, finite, convex semidefinite program (SDP) for FIR mask design. The guarantee is rigorous, but the formulation introduces Gram matrices with $\mathcal{O}(M^2)$ semidefinite variables for an order-$M$ response, and the SDP cost explodes: in our experiments it is already $48\times$ slower than our method at $N=100$ and is intractable beyond $N\approx 150$.

A third line of work, \emph{safe screening}, accelerates constrained optimization by proving that constraints (or features) are inactive at the optimum before or during the solve \cite{11,12,13,14}. El Ghaoui \textit{et al.} \cite{11} introduced safe rules for the LASSO; Fercoq \textit{et al.} \cite{12} gave dynamic GAP-Safe rules driven by the duality gap; Dantas \textit{et al.} \cite{13} expanded these boundaries; Mialon \textit{et al.} \cite{14} used ellipsoidal (Mahalanobis) regions for empirical risk minimization; Tran \textit{et al.} \cite{19} recently unified safe-region constructions. All of these screen a \emph{finite} constraint or feature set. None addresses the semi-infinite structure of mask-constrained design, and---crucially for what follows---we show the spherical regions used by GAP-Safe rules are structurally too loose to certify a frequency band.

This paper resolves the tension between sound-but-slow (KYP-SDP) and fast-but-unsound (dense grid). Our contributions are:
\begin{itemize}
\item \textbf{A certified semi-infinite PCLS solver.} A coarse-grid QP plus a feasibility-restoring exchange yields a continuum-feasible design $x_{\mathrm{f}}$ with a numerically stable duality gap $G$ that certifies near-optimality, $f(x_{\mathrm{f}})-f(x^\star_\infty)\le G$ (Lemma~\ref{lem:ellipsoid}).
\item \textbf{Exact band certificates.} The Mahalanobis safe ellipsoid provably contains the semi-infinite optimum; for each frequency sub-band we compute \emph{exactly}---by Chebyshev colleague rootfinding on a trigonometric polynomial---whether the whole band is inactive at the optimum (Theorem~\ref{thm:band}). Certified bands are dropped, collapsing the design to a tiny reduced QP (up to $21\times$ fewer constraints).
\item \textbf{Optimality and necessity.} We prove the Mahalanobis ellipsoid is the tightest quadratic safe region for PCLS (Theorem~\ref{thm:optimal}), and we show the certificate is \emph{only} possible in this geometry: the spherical radius is provably $\sqrt{(n_{\mathrm{obj}}/2+\mu)/\mu}$ times larger (Proposition~\ref{prop:necessity}), i.e., $10^3$--$10^4$ times too loose in typical designs.
\item \textbf{Unified, validated, fast.} The same framework handles FIR filter design ($n>p$, Cholesky path) and ULA beamforming in the electrical-angle domain ($n<p$, Woodbury path). Certified-optimal designs are obtained at grid-QP cost: up to $48\times$ faster than the exact KYP-SDP and faster than the uncertified dense grid at large order.
\end{itemize}

\section{Problem Formulation}
\label{sec:problem}

\subsection{Semi-infinite PCLS}
For a type-I linear-phase FIR filter of even order $N$, the amplitude response with $p=N/2+1$ cosine coefficients $x=[a_0,\dots,a_M]^T$, $M=N/2$, is
\begin{equation}
H(\omega)=c(\omega)^T x,\qquad c(\omega)=[1,\cos\omega,\dots,\cos M\omega]^T .
\end{equation}
The same object describes a uniform linear array (ULA) beampattern in the electrical angle $\psi=\pi\sin\theta$ (Section~\ref{sec:ula}). The PCLS design is the semi-infinite program
\begin{equation}
\label{eq:sip}
\min_{x}\ f(x)\ \ 
\text{s.t.}\ \ c(\omega)^{T} x\le d(\omega)\ \ \forall\,\omega\in\Omega,
\end{equation}
with $f(x):=\frac12\|Ax-y\|_2^2+\frac{\mu}{2}\|x\|_2^2$, where $x\in\mathbb{R}^p$, $A\in\mathbb{R}^{n\times p}$ and $y$ encode the weighted LS objective on an $n$-point objective grid (transition bands excluded), $\mu>0$, and $\Omega$ is a finite union of continuum bands with piecewise-constant masks. Two-sided constraints $|H(\omega)|\le\delta$ are the pair $c^Tx\le\delta$, $-c^Tx\le\delta$.

\subsection{Grid relaxation and the dual}
Discretizing $\Omega$ into $m$ grid points with rows $c_i^T=c(\omega_i)^T$ and bounds $d_i$ gives the finite QP $(\mathcal P)$ with $C\in\mathbb{R}^{m\times p}$, $d\in\mathbb{R}^m$. With multipliers $\nu\in\mathbb{R}^m_+$, standard Lagrangian duality \cite{17} gives $x_\nu=H(A^Ty-C^T\nu)$, $H=(A^TA+\mu I)^{-1}$, and the dual
\begin{equation}
\label{eq:dual}
q(\nu)=-\tfrac12 (A^Ty-C^T\nu)^T H (A^Ty-C^T\nu)+\tfrac12\|y\|_2^2-d^T\nu .
\end{equation}
A finitely supported $\nu\ge0$ is dual-feasible for the semi-infinite problem \eqref{eq:sip}, and weak duality gives $q(\nu)\le f(x^\star_\infty)$ for the SIP optimum $x^\star_\infty$.

\subsection{The numerically stable gap}
Direct evaluation of $G=f(x)-q(\nu)$ suffers catastrophic cancellation because $f$ and $q$ are large and nearly equal at a good solution. We instead use the exact, cancellation-free identity
\begin{equation}
\label{eq:gap}
f(x)-q(\nu)=\underbrace{\nu^T(d-Cx)}_{\ge0\ (\text{comp.\ slack.})}
+\underbrace{\tfrac12\|x-x_\nu\|_{H^{-1}}^2}_{\ge0\ (\text{displacement})},
\end{equation}
valid because $f$ is quadratic and $x_\nu$ minimizes $L(\cdot,\nu)$; both terms are nonnegative for feasible $x$ and $\nu\ge0$.

\section{Mahalanobis Band Screening}
\label{sec:band}

\subsection{The safe ellipsoid contains the semi-infinite optimum}
\begin{lemma}[Safe ellipsoid for the SIP]
\label{lem:ellipsoid}
Let $x_{\mathrm{f}}$ be feasible for \eqref{eq:sip} (continuum-feasible) and $\nu\ge0$ finitely supported. Let $G=f(x_{\mathrm{f}})-q(\nu)$ and $x_\nu=H(A^Ty-C^T\nu)$. Then
\begin{equation}
\label{eq:ell}
\tfrac12\|x^\star_\infty-x_\nu\|_{H^{-1}}^2\le G ,
\end{equation}
i.e., $x^\star_\infty\in\mathcal E=\{z:\tfrac12\|z-x_\nu\|_{H^{-1}}^2\le G\}$.
\end{lemma}
\begin{IEEEproof}
$L(x,\nu)=f(x)+\nu^T(Cx-d)$ is quadratic with Hessian $H^{-1}$, minimized at $x_\nu$, so $L(x,\nu)=q(\nu)+\tfrac12\|x-x_\nu\|_{H^{-1}}^2$. At $x=x^\star_\infty$ (feasible, so $\nu^T(Cx^\star_\infty-d)\le0$), $q(\nu)+\tfrac12\|x^\star_\infty-x_\nu\|_{H^{-1}}^2=L(x^\star_\infty,\nu)\le f(x^\star_\infty)\le f(x_{\mathrm{f}})$, where the last step uses that $x_{\mathrm{f}}$ is feasible and $x^\star_\infty$ optimal. Rearranging gives \eqref{eq:ell}.
\end{IEEEproof}

The center $x_\nu$ is the dual point's primal image; the gap \eqref{eq:gap} makes $G$ computable without cancellation. Lemma~\ref{lem:ellipsoid} is the Mahalanobis analogue of the GAP-Safe sphere \cite{12}, but applied to the \emph{semi-infinite} optimum and centered at $x_\nu$ rather than a primal iterate.

\subsection{Exact band certificates}
\begin{theorem}[Band screening]
\label{thm:band}
Let $(x_{\mathrm{f}},\nu)$ be as in Lemma~\ref{lem:ellipsoid} with gap $G$, and let $q(\omega):=c(\omega)^T H c(\omega)$. If for a sub-band $\mathcal B=[\omega_a,\omega_b]$ with constant bound $d$,
\begin{equation}
\label{eq:bandtest}
\max_{\omega\in\mathcal B} c(\omega)^T x_\nu+\sqrt{2G\cdot\max_{\omega\in\mathcal B}q(\omega)}<d ,
\end{equation}
then $c(\omega)^T x^\star_\infty<d$ for all $\omega\in\mathcal B$: the entire continuum sub-band is inactive at the optimum and may be dropped.
\end{theorem}
\begin{IEEEproof}
For any $z\in\mathcal E$, Cauchy--Schwarz in the $H^{-1}$-norm gives
$c(\omega)^Tz=c(\omega)^Tx_\nu+c(\omega)^T(z-x_\nu)\le c(\omega)^Tx_\nu+\sqrt{q(\omega)}\sqrt{2G}$,
using $\|z-x_\nu\|_{H^{-1}}^2\le 2G$ and $c^T(z-x_\nu)=(H^{1/2}c)^T H^{-1/2}(z-x_\nu)$. Taking the maximum over $\omega\in\mathcal B$ and using \eqref{eq:bandtest} gives $c(\omega)^Tz<d$ on $\mathcal B$; since $x^\star_\infty\in\mathcal E$, the claim follows.
\end{IEEEproof}

Both maxima in \eqref{eq:bandtest} are computed \emph{exactly}. Since $c(\omega)^Tx_\nu=\sum_k x_{\nu,k}\cos k\omega$ and $q(\omega)=\sum_\ell q_\ell\cos\ell\omega$ are trigonometric polynomials, with $u=\cos\omega$ they are polynomials in the Chebyshev basis (the response coefficients are $x_\nu$ itself; the coefficients of $q$ follow from $\cos j\omega\cos k\omega=\frac12[\cos(j-k)\omega+\cos(j+k)\omega]$). Exact extrema on $[\cos\omega_b,\cos\omega_a]$ are obtained from the real roots of the derivative via the colleague (Boyd) matrix, accurate to $\sim10^{-12}$ at negligible cost ($\approx 40$\,ms at $N=200$). This is what makes the certificate \emph{exact over the continuum}, in contrast to dense sampling which only checks a grid.

\subsection{Optimality of the Mahalanobis geometry}
\begin{theorem}[Tightest quadratic safe region]
\label{thm:optimal}
Among all regions $\{z:(z-x)^TP(z-x)\le 2G\}$ with $P\succ0$ that are valid uniformly over the family of PCLS problems with Hessian $H^{-1}$, the choice $P=H^{-1}$ (the Mahalanobis ellipsoid) minimizes the volume.
\end{theorem}
\begin{IEEEproof}
Consider the unconstrained instance ($C=0$): then $x^\star=x_\nu=HA^Ty$ and $G=\tfrac12\|x-x^\star\|_{H^{-1}}^2$ exactly. Validity for all such instances requires $\|x-x^\star\|_P^2\le\|x-x^\star\|_{H^{-1}}^2$ for all $x$, i.e., $P\preceq H^{-1}$. The volume is proportional to $\det(P^{-1})$, minimized at $P=H^{-1}$ subject to $P\preceq H^{-1}$.
\end{IEEEproof}

\subsection{Necessity: spherical regions cannot certify bands}
GAP-Safe rules \cite{12,13} use the spherical region $\|z-x\|_2^2\le 2G/\mu$ from the $\mu$-strong convexity, giving the test $c^Tx+\sqrt{2G/\mu}\,\|c\|<d$. The certificate radius is therefore $\sqrt{2G/\mu}\,\|c(\omega)\|$ versus our $\sqrt{2G\,q(\omega)}$.
\begin{proposition}[Radius ratio for cosine-structured PCLS]
\label{prop:necessity}
Let the objective matrix $A$ consist of $n_{\mathrm{obj}}$ cosine rows (weighted LS over a frequency grid). Then, under the discrete-cosine orthogonality idealization,
\begin{equation}
\label{eq:ratio}
\frac{R_{\mathrm{sph}}}{R_{\mathrm{Mah}}}
=\sqrt{\frac{\|c(\omega)\|_2^2}{\mu\, q(\omega)}}
\;\approx\;\sqrt{\frac{n_{\mathrm{obj}}/2+\mu}{\mu}} .
\end{equation}
\end{proposition}
\begin{IEEEproof}[Sketch]
Cosine rows are approximately orthogonal: $A^TA\approx\tfrac{n_{\mathrm{obj}}}{2}\,\mathrm{diag}(2,1,\dots,1)$, so on the cosine subspace $H\approx(n_{\mathrm{obj}}/2+\mu)^{-1}I$ and $q(\omega)=c^THc\approx\|c(\omega)\|^2/(n_{\mathrm{obj}}/2+\mu)$. The spherical radius uses $\|c(\omega)\|/\sqrt\mu$; the ratio is \eqref{eq:ratio}.
\end{IEEEproof}
For typical designs ($n_{\mathrm{obj}}\approx 7p$, $\mu=10^{-4}$) the ratio is $10^3$--$10^4$: the spherical certificate is three to four orders of magnitude too loose. Fig.~\ref{fig:necessity} confirms \eqref{eq:ratio} to within $5\%$ and shows that as the gap grows toward practical levels the spherical certificate collapses while the Mahalanobis certificate persists (Section~\ref{sec:exp}).

\subsection{The certified pipeline}
Algorithm~1 collects the method. The exchange loop (Stage 2) restores exact continuum feasibility by adding the worst violating extremum per band (located exactly by rootfinding) and re-solving; it terminates in a few rounds because the coarse grid is already nearly feasible. The certificate (Stage 3) then drops redundant bands, and Stage 4 confirms the compression is lossless.

\medskip
\noindent\fbox{\parbox{0.95\linewidth}{\small
\textbf{Algorithm 1} Certified Semi-Infinite PCLS via Band Screening\\[2pt]
\textbf{Input:} objective $(A,y,\mu)$, bands $\{(\omega_a,\omega_b,d_\pm)\}$; coarse density $\rho_0$.\\[1pt]
1.\ \emph{Coarse QP}: grid $\Omega$ at $\rho_0 p$ points/band, solve for $(x,\nu)$.\\
2.\ \emph{Exchange}: while $\exists$ continuum violation (exact rootfinding), add the argmax extremum per violating band, re-solve $\to$ $x_{\mathrm{f}}$ (feasible), $\nu$.\\
3.\ \emph{Certificate}: $G$ from \eqref{eq:gap}; for each sub-band evaluate \eqref{eq:bandtest} exactly; drop certified bands.\\
4.\ \emph{Compressed QP}: solve on uncertified bands (dense) $+$ exchange points; verify $\|x_{\mathrm{red}}-x_{\mathrm{f}}\|$.\\
\textbf{Output:} certified design $x_{\mathrm{f}}$ with gap $G$; redundancy map.
}}

\subsection{Complexity}
Let $p=N/2+1$. The coarse QP has $m_0\approx 2\rho_0 p\beta$ constraints ($\beta$ = total band fraction). Stage-2 QP solves dominate; each costs what the underlying solver charges for a modest QP. The certificates cost two colleague rootfindings (degrees $M$ and $2M$) plus per-sub-band evaluations: $\approx40$\,ms at $N=200$. When $n<p$ (ULA calibration), $H$-actions use the Woodbury identity $H=\mu^{-1}I-\mu^{-1}A^T(\mu I+AA^T)^{-1}A$, reducing inversion from $\mathcal O(p^3)$ to $\mathcal O(n^3)$; when $n\ge p$ we Cholesky-factor $A^TA+\mu I$ directly. The dense grid, by contrast, must carry $m\approx 30p$ constraints and still provides no certificate.

\section{Numerical Experiments}
\label{sec:exp}

All experiments use Python with double precision; QPs are solved by OSQP \cite{15} (exchange, accurate duals) and Clarabel \cite{16} (compressed QP). Exact extrema use Chebyshev colleague rootfinding. We design type-I linear-phase FIR filters; specs are set to a fixed fraction of the unconstrained LS peak sidelobe so that the peak constraints genuinely bind. All designs are verified by exact continuum rootfinding.

\subsection{Motivating example: dense grids silently violate}
\label{sec:motiv}
\begin{figure}[t]
\centering
\includegraphics[width=\linewidth]{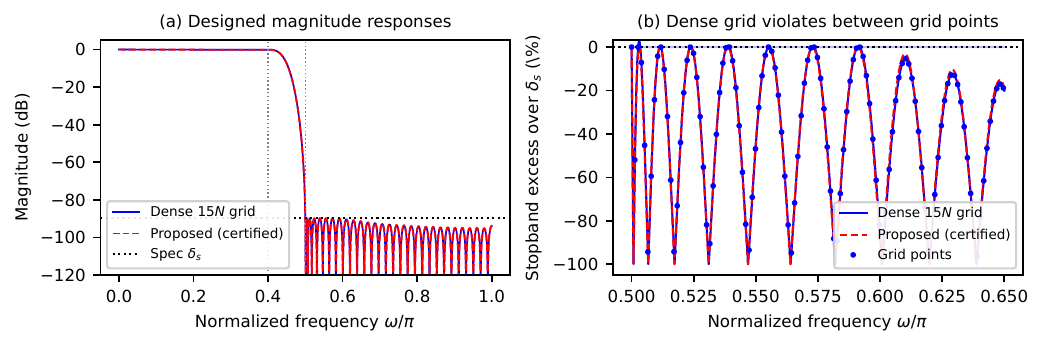}
\caption{(a) Magnitude responses; (b) stopband excess over $\delta_s$ (\%). The dense $15N$ grid (blue) satisfies the spec at grid points (dots) but violates it between them; the proposed design (red, dashed) is certified.}
\label{fig:motivating}
\end{figure}

A lowpass design ($N=100$, $\omega_p=0.4\pi$, $\omega_s=0.5\pi$, $\delta_p=0.01$, $\delta_s=3.23\times10^{-5}$, half the unconstrained LS peak) solved on the standard $15N$ grid satisfies every grid constraint, yet exact rootfinding reveals a $2.7\%$ stopband violation between grid points (Fig.~\ref{fig:motivating}). Table~\ref{tab:density} shows the violation persists (decreasing but nonzero) up to a $200N$ grid ($18\,360$ constraints, $3.05$\,s), while our method certifies feasibility in $0.12$\,s. \emph{Even at $200N$---thirteen times standard practice---feasibility is not restored; and no grid, however dense, certifies itself.} Nor is this a fluke of one specification: at the two tightest settings ($0.3$ and $0.5$ times the unconstrained peak) the $15N$ grid violates the continuum by $0.9\%$ and $2.65\%$ of the spec---precisely the regime in which PCLS is used---while looser settings happen to be feasible but remain uncertified.

\begin{table}[t]
\caption{Dense-grid QP at increasing density never certifies feasibility ($N=100$, tight spec). The proposed method (with a $10^{-7}$ safety margin, hence strictly feasible---negative violation) certifies.}
\label{tab:density}
\centering
\begin{tabular}{cccc}
\toprule
grid density & $m$ & continuum violation & certified?\\
\midrule
$8N$ & 734 & $+1.71\times10^{-6}$ & no\\
$15N$ & 1376 & $+8.58\times10^{-7}$ & no\\
$30N$ & 2754 & $+2.39\times10^{-7}$ & no\\
$50N$ & 4590 & $+4.63\times10^{-8}$ & no\\
$100N$ & 9180 & $+4.17\times10^{-8}$ & no\\
$200N$ & 18360 & $+1.87\times10^{-9}$ & no\\
\midrule
proposed & 366$\to$1164 & $-9.97\times10^{-8}$ & \textbf{yes}\\
\bottomrule
\end{tabular}
\end{table}

\subsection{Scaling: certified design at grid-QP cost}
\begin{figure}[t]
\centering
\includegraphics[width=0.82\linewidth]{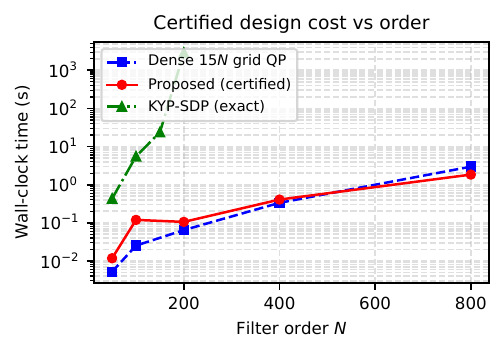}
\caption{Certified-design cost vs filter order. The KYP-SDP (exact) diverges; the dense grid is uncertified; the proposed method is certified and scales like the grid QP.}
\label{fig:scaling}
\end{figure}

Table~\ref{tab:scaling} compares wall-clock time (mean $\pm$ std over 10 runs) for certified designs across filter order. The KYP-SDP \cite{10} is exact but its cost explodes: $0.43$\,s at $N=50$, $5.5$\,s at $N=100$, $24$\,s at $N=150$, and $2.9\times10^{3}$\,s at $N=200$---beyond which it is impractical. The dense $15N$ grid is fast but uncertified and (at $N=100$) infeasible. Our method is certified throughout, is $48\times$ faster than the SDP at $N=100$, and at $N=800$ is \emph{faster than the dense grid} while also certifying. Fig.~\ref{fig:scaling} shows the crossover: the dense grid's uncertified speed advantage vanishes at large order, while the SDP curve diverges. Run-to-run variability is small (relative std $<3\%$ at $N\ge100$). The certificate is quantitatively meaningful: the relative gap $G/f(x_{\mathrm{f}})$ is below $3.4\times10^{-6}$ at every order, and where the exact KYP-SDP is tractable ($N=50,100$) our objective matches the SDP optimum to $4.5\times10^{-6}$ relative---the certified design is the true semi-infinite optimum.

\begin{table}[t]
\caption{Wall time (mean $\pm$ std over 10 runs), continuum certification, and certified relative optimality gap $G/f(x_{\mathrm{f}})$. The dense grid is never certified (it is a discretization heuristic) and at $N=100$ it provably violates the continuum spec ($^\ast$). The KYP-SDP is certified but its cost explodes ($2.9\times10^{3}$\,s at $N=200$; impractical beyond---dash). The proposed method is certified at every order, with relative gap below $3.4\times10^{-6}$ throughout.}
\label{tab:scaling}
\centering
\footnotesize
\setlength{\tabcolsep}{2pt}
\begin{tabular}{ccccc}
\toprule
$N$ & dense $15N$ (s) & KYP-SDP (s) & proposed (s) & rel.\ gap\\
\midrule
50 & $0.005\!\pm\!0.000$ & 0.43 & $0.015\!\pm\!0.012$ & $3.8\!\times\!10^{-13}$\\
100 & $0.025\!\pm\!0.000$$^\ast$ & 5.52 & $0.115\!\pm\!0.001$ & $9.5\!\times\!10^{-7}$\\
200 & $0.063\!\pm\!0.001$ & $2.9\!\times\!10^{3}$ & $0.106\!\pm\!0.001$ & $2.4\!\times\!10^{-10}$\\
400 & $0.333\!\pm\!0.004$ & --- & $0.418\!\pm\!0.011$ & $5.2\!\times\!10^{-8}$\\
800 & $3.146\!\pm\!0.119$ & --- & $1.876\!\pm\!0.024$ & $3.3\!\times\!10^{-6}$\\
\bottomrule
\end{tabular}
\end{table}

\begin{figure}[t]
\centering
\includegraphics[width=0.9\linewidth]{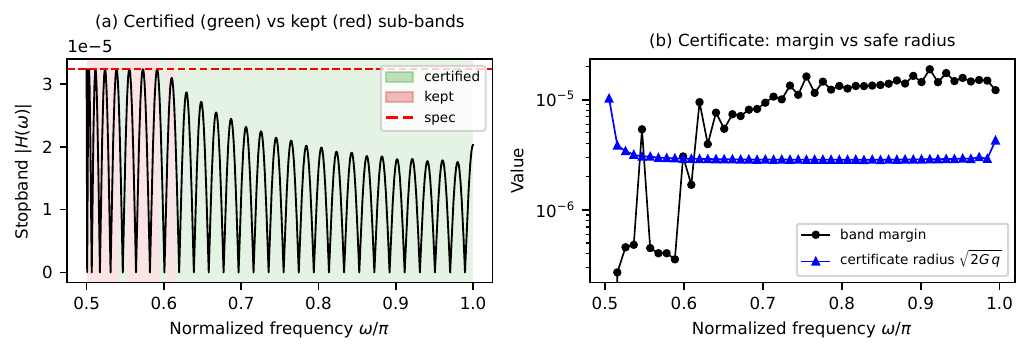}
\caption{(a) Stopband response with certified (green) vs kept (red) sub-bands. (b) Per-sub-band margin vs certificate radius $\sqrt{2Gq}$: wherever the margin exceeds the radius, the band is provably inactive.}
\label{fig:regions}
\end{figure}

Fig.~\ref{fig:regions} shows the certificate at work: after the coarse solve, the Mahalanobis ellipsoid certifies $91\%$ of the stopband sub-bands inactive (green), concentrating the reduced problem at the band edge (red). The compressed QP uses up to $21\times$ fewer constraints than the dense grid ($128$ vs $2726$ at $N=200$) and recovers the certified design to within $\|x_{\mathrm{red}}-x_{\mathrm{f}}\|_2\le6\times10^{-3}$ at every order.

\subsection{Necessity of the Mahalanobis geometry}
\begin{figure}[t]
\centering
\includegraphics[width=0.9\linewidth]{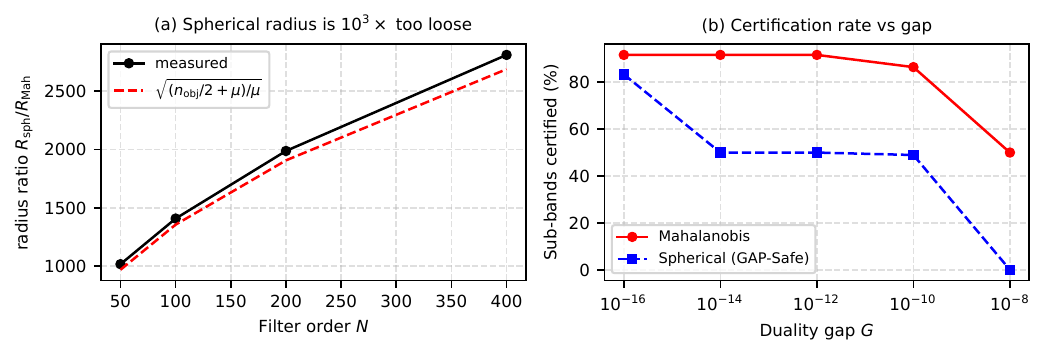}
\caption{(a) Measured vs predicted radius ratio. (b) Fraction of continuum sub-bands certified vs duality gap.}
\label{fig:necessity}
\end{figure}

Fig.~\ref{fig:necessity}(a) confirms the radius-ratio law \eqref{eq:ratio}: the spherical certificate radius is $10^3$--$10^4$ times the Mahalanobis radius across orders, matching $\sqrt{(n_{\mathrm{obj}}/2+\mu)/\mu}$ within $5\%$. Fig.~\ref{fig:necessity}(b) shows the consequence. At a converged gap ($G\approx10^{-16}$) both rules certify exactly the strictly inactive bands, but the spherical certificate collapses as the gap grows---from $83\%$ to $50\%$ already at $G=10^{-14}$, and to zero at $G=10^{-8}$---whereas the Mahalanobis certificate retains $92\%$ for $G\le10^{-12}$, $86\%$ at $G=10^{-10}$, and $50\%$ even at $G=10^{-8}$. Practical gaps are never near zero \emph{during} a solve: applying the certificate inside dual projected-gradient ascent, whose gap stays above $10^{-9}$ until late iterations, the Mahalanobis rule certifies $50$--$71\%$ of the continuum well before convergence while the spherical rule certifies no band at any iteration, enabling early truncation of the working set in any gap-exposing solver. Across regularization levels $\mu=10^{-2}$--$10^{-6}$ the spherical rule never certifies more bands than the Mahalanobis rule, and its deficit explodes in the ill-conditioned regime ($0\%$ vs $58\%$ at $\mu=10^{-5}$). The certificate is effective only in the Mahalanobis geometry.

\subsection{ULA beamformer with a continuum sidelobe mask}
\label{sec:ula}
\begin{figure}[t]
\centering
\includegraphics[width=0.85\linewidth]{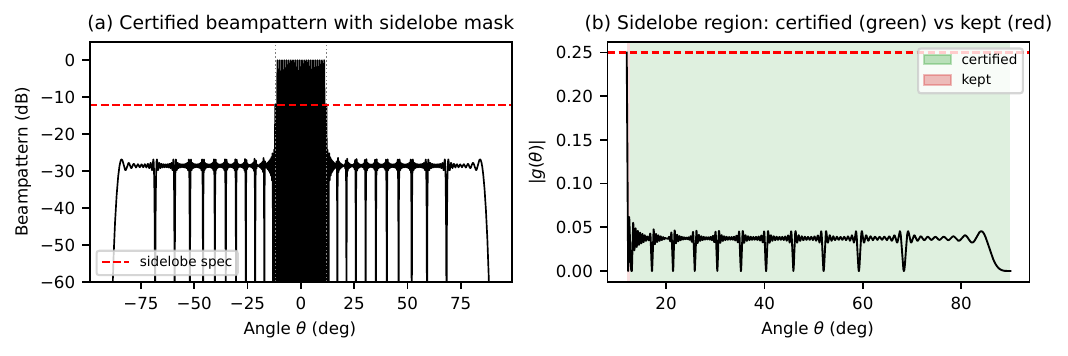}
\caption{(a) Certified beampattern and the continuum sidelobe mask. (b) Sidelobe region with certified (green) vs kept (red) angular sub-bands.}
\label{fig:ula}
\end{figure}

For a ULA with real symmetric weights, the amplitude response in the electrical angle $\psi=\pi\sin\theta$ is the cosine polynomial $g(\psi)=\sum_k x_k\cos k\psi$---identical in form to the FIR response---so the exact certificates apply verbatim. We design a $511$-element array with real symmetric weights ($p=256$ free coefficients) against $n=48$ calibration pilots ($n<p$, Woodbury regime), with a unit-gain mainbeam target and a continuum sidelobe mask $|\,g(\psi)|\le0.25$ for $|\theta|>12^\circ$. Over 10 random seeds (random calibration matrix and target), the dense $15N$ grid ($7676$ constraints) takes $11.1$\,s on average while our certified pipeline takes $1.18$\,s---a $9.4\times$ mean speedup (std $0.6\times$)---certifying $99.0\%\pm0.0\%$ of sub-bands inactive with exact continuum feasibility (Fig.~\ref{fig:ula}).

\subsection{Robustness and generality}
The certificate is insensitive to its knobs: across coarse densities $\rho_0\in\{2,4,8\}$ and sub-band counts $n_{\mathrm{sub}}\in\{24,\dots,192\}$, the certified fraction stays within $97.9$--$99.7\%$ and the certification cost stays below $0.1$\,s; across spec tightness ($0.5$--$0.9$ of the unconstrained peak) it stays at $99\%$. A multiband (bandpass) design with a binding stopband spec certifies identically ($99\%$ of sub-bands), confirming the method is not specific to lowpass masks.

\section{Conclusion}
We introduced Mahalanobis band screening for semi-infinite peak-constrained least-squares design. The method produces certified-optimal designs---provably continuum-feasible and provably near-optimal---at grid-QP cost, by proving entire frequency or angular bands inactive at the optimum via exact Chebyshev-colleague certificates. We proved the Mahalanobis ellipsoid is the tightest quadratic safe region and that the certificate is impossible with spherical (GAP-Safe) regions, whose radius is $\sqrt{(n_{\mathrm{obj}}/2+\mu)/\mu}$ times too large. The framework unifies FIR filter design and ULA beamforming and accelerates both. Extending the certificates to 2-D masks and measured array data are natural next steps, as is integrating the screening trigger into interior-point solvers for end-to-end certified design.

\end{document}